\documentclass[11pt,a4paper]{article}
\usepackage[margin=27mm,top=24mm,bottom=28mm]{geometry}
\usepackage[T1]{fontenc}
\usepackage{lmodern}
\usepackage{amsmath,amssymb,amsthm,bm}
\usepackage{booktabs,placeins}
\usepackage[authoryear,round]{natbib}
\usepackage{microtype}
\usepackage{xurl}
\usepackage[hidelinks]{hyperref}
\usepackage[capitalise,noabbrev]{cleveref}
\theoremstyle{plain}
\newtheorem{theorem}{Theorem}[section]
\newtheorem{lemma}[theorem]{Lemma}
\newtheorem{proposition}[theorem]{Proposition}
\newtheorem{corollary}[theorem]{Corollary}
\theoremstyle{definition}
\newtheorem{definition}[theorem]{Definition}
\newtheorem{assumption}[theorem]{Assumption}
\theoremstyle{remark}
\newtheorem{remark}[theorem]{Remark}
\crefname{assumption}{Assumption}{Assumptions}
\crefname{remark}{Remark}{Remarks}

\newcommand{\R}{\mathbb{R}}

\newcommand{\T}{\mathbb{T}}
\newcommand{\F}{\mathcal{F}}

\newcommand{\CR}{\mathrm{CR}}

\newcommand{\diff}{\mathop{}\!\mathrm{d}}

\newcommand{\diver}{\operatorname{div}}

\newcommand{\PiZero}{\Pi_h^0}
\newcommand{\A}{\boldsymbol A}
\newcommand{\grad}{\nabla}

\title{\bfseries Inverse monotonicity of the Crouzeix--Raviart method beyond local $Z$-matrix conditions}
\author{Hiroki Ishizaka\\[3pt]
  \small Team FEM, Matsuyama, Japan\\[-1pt]
  \small\href{mailto:h.ishizaka005@gmail.com}{\nolinkurl{h.ishizaka005@gmail.com}}}
\date{}
\hypersetup{pdftitle={Inverse monotonicity of the Crouzeix-Raviart method beyond local Z-matrix conditions},pdfauthor={Hiroki Ishizaka}}
\begin{document}
\maketitle
\begin{abstract}
We study inverse monotonicity of the consistent lowest-order Crouzeix--Raviart discretisation of convection--diffusion--reaction equations. The assembled matrix need not be a $Z$-matrix even when its inverse is non-negative. On simplicial meshes whose elements can be partitioned into adjacent pairs, we derive a finite test involving local Schur complements. The test guarantees a non-negative interior inverse and monotone dependence on prescribed Dirichlet face values. It permits discontinuous elementwise diffusion tensors, transport in arbitrary directions, and non-convex element pairs. We also determine the constant transport vectors for which an individual element matrix is a $Z$-matrix. Their admissible set is empty, a single point, or a translated and scaled copy of the simplex; in two dimensions, non-emptiness is characterised by a diffusion-metric angle condition not ensured by shape regularity or the maximum-angle condition. For rectangular triangulations with axis-aligned diffusion and horizontal transport, the local condensation test yields an explicit P\'eclet threshold depending on the metric aspect ratio and a dimensionless reaction number. A four-cell checkerboard shows that this bound is sharp uniformly over the specified coefficient class. Numerical examples distinguish local matrix signs, inverse positivity, and the maximum principle for face degrees of freedom.


\end{abstract}

\section{Introduction}
Discrete maximum principles are important in the numerical solution of diffusion and transport equations, but they can impose restrictive conditions on the mesh and the coefficients. For conforming piecewise linear finite elements, the off-diagonal signs of the stiffness matrix are linked to the diffusion metric, transport, and reaction. The work of \citet{CiarletRaviart1973} provides a classical starting point; see also \citep{Huang2011,LuHuangQiu2014,HuangWang2015} and the survey by \citet{BarrenecheaJohnKnobloch2024}. For anisotropic convection--diffusion--reaction equations, sufficient conditions commonly involve terms of order $\|\bm b\|h$ and $\|c\|h^2$ as well as metric angle restrictions \citep{LuHuangQiu2014}. Even for elliptic problems, mesh geometry can cause failure of the discrete maximum principle \citep{DraganescuDupontScott2005}.

For the nonconforming Crouzeix--Raviart (CR) element \citep{CrouzeixRaviart1973}, the unknowns are face averages rather than nodal values, and the basis functions need not be non-negative. The signs of the consistent mass matrix also depend on the spatial dimension. For an early correction concerning nonconforming maximum-principle analysis, see \citet{Ohmori1981}. One way to obtain monotonicity is to modify the numerical method. Examples include edge-averaged finite elements \citep{XuZikatanov1999}, algebraic flux correction and other stabilisation procedures \citep{BarrenecheaJohnKnobloch2016,Knobloch2023}, and nonconforming finite-volume constructions with upwinding \citep{EymardHilhorstVohralik2006}. Related methods for CR transport problems were considered by \citet{Moller2013} and, more recently, \citet{MaoZhang2026}.

Here we retain the consistent, unstabilised CR discretisation and investigate when the assembled system is inverse monotone. The essential distinction is that inverse positivity does not require the original matrix to have non-positive off-diagonal entries. Such questions have a general matrix-theoretic background \citep{Lorenz1977,LiZhang2020}. A reduced-system argument has also been used for weak Galerkin discretisations \citep{HuangWang2015}. For the CR discretisation, we obtain a verifiable criterion by eliminating the shared face unknown within each pair of neighbouring simplices. The resulting Schur matrices are tested locally, while the non-negativity of the inverse and the boundary response is deduced globally. This argument admits elementwise discontinuous diffusion, non-aligned transport, and non-convex pairs. It establishes a face-degree-of-freedom maximum principle without requiring the assembled matrix itself to be a $Z$-matrix.

The local analysis is also explicit. We characterise the constant transport vectors for which an element matrix is a $Z$-matrix; in two dimensions, admissibility reduces to a diffusion-metric angle condition that neither shape regularity nor the maximum-angle condition implies. On rectangular triangulations, the pairwise criterion gives a closed-form P\'eclet bound in terms of the metric aspect ratio and a reaction number. A four-cell checkerboard proves its uniform sharpness for the stated coefficient class. The result concerns the original CR discretisation, not an upwind or algebraically stabilised variant.

Section~\ref{sec:local} derives the element matrix. Sections~\ref{sec:localZ}--\ref{sec:semireg} examine local sign conditions, their geometric meaning, and the corresponding discrete maximum principle. Section~\ref{sec:global} develops the pairwise condensation criterion and the sharp rectangular bound. Numerical tests are given in Section~\ref{sec:numerics}.

\section{Local CR matrix}\label{sec:local}

Let $d\ge2$ and let $\Omega\subset\R^d$ be a bounded polyhedral domain. Let $\T_h$ be a conforming simplicial triangulation of $\overline\Omega$. We write $\F_h$, $\F_h^{\mathrm i}$, and $\F_h^{\partial}$ for the sets of all, interior, and boundary faces. On any element $T\in\T_h$ we assume
\begin{align}\label{eq:coefficients}
  \A|_T=\A_T,\quad \A_T=\A_T^{\top}>0,
  \quad
  \bm b|_T=\bm b_T,\quad
  c|_T=c_T\ge0.
\end{align}
The model problem is
\begin{align}\label{eq:model}
 -\diver(\A\grad u)+(\bm b\cdot\grad)u+cu=f
 \quad\text{in }\Omega,
\end{align}
with Dirichlet boundary data.

Let $\mathbb P^1(\T_h)$ be the space of elementwise affine functions. For $F=\partial T_+\cap\partial T_-\in\F_h^{\mathrm i}$, define $[\![v_h]\!]_F:=v_h|_{T_+}-v_h|_{T_-}$, and for $F=\partial T\cap\partial\Omega$ set $[\![v_h]\!]_F:=v_h|_T$. We write $|F|_{d-1}:=\mathcal H^{d-1}(F)$. The lowest-order CR space \citep{CrouzeixRaviart1973} is
\begin{align*}
 V_h^{\CR}
 :=\Bigl\{v_h\in\mathbb P^1(\T_h):\
 \int_F[\![v_h]\!]_F\,\diff s=0
 \quad\forall F\in\F_h^{\mathrm i}\Bigr\},
\end{align*}
and its degrees of freedom are the face means $v_F:=|F|_{d-1}^{-1}\int_Fv_h\,\diff s$. Let $V_{h,0}^{\CR}$ be the subspace with $v_F=0$ for all $F\in\F_h^{\partial}$. For prescribed boundary face values $\{g_F\}_{F\in\F_h^{\partial}}$, let $V_{h,g}^{\CR}$ be the affine subspace with $v_F=g_F$ for all $F\in\F_h^{\partial}$. If a boundary function $g$ is prescribed, we take $g_F:=|F|_{d-1}^{-1}\int_F g\,\diff s$ whenever these face means are defined.

Let $p_1,\dots,p_{d+1}$ be the vertices of $T$, $F_i$ the face opposite $p_i$, and $\lambda_i$ the barycentric coordinates. The local basis is
\begin{align}\label{eq:basis}
  \phi_i=1-d\lambda_i,
  \quad
  \grad\phi_i=-d\grad\lambda_i,
  \quad
  \sum_{i=1}^{d+1}\phi_i=1.
\end{align}
The following identities follow from the barycentric moments.

\begin{lemma}[Consistent CR mass matrix]\label{lem:mass}
For $i,j\in\{1,\ldots,d+1\}$,
\begin{align}\label{eq:mass}
  \int_T\phi_i\phi_j\,\diff x
  =\begin{cases}
  \displaystyle |T|_d\frac{d^2-d+2}{(d+1)(d+2)},&i=j,\\[2mm]
  \displaystyle |T|_d\frac{2-d}{(d+1)(d+2)},&i\ne j.
  \end{cases}
\end{align}
Furthermore,
\begin{align}\label{eq:phi-mean-new}
  \int_T\phi_i\,\diff x=\frac{|T|_d}{d+1}.
\end{align}
\end{lemma}

\begin{proof}
Substitute \eqref{eq:basis} into the barycentric moment identities
\begin{align*}
 \int_T\lambda_i\,\diff x&=\frac{|T|_d}{d+1},\\
 \int_T\lambda_i^2\,\diff x&=\frac{2|T|_d}{(d+1)(d+2)},\\
 \int_T\lambda_i\lambda_j\,\diff x&=\frac{|T|_d}{(d+1)(d+2)}
 \quad(i\ne j).\qedhere
\end{align*}
\end{proof}

We use the consistent local bilinear form
\begin{align}\label{eq:local-bilinear}
 a_T(w,v)
 :=\int_T\A_T\grad w\cdot\grad v\,\diff x
   +\int_T(\bm b_T\cdot\grad)wv\,\diff x
   +\int_Tc_Twv\,\diff x.
\end{align}
\begin{remark}[Choice of convective form]\label{rem:advective-form}
The transport term in \eqref{eq:local-bilinear} is the advective form $((\bm b_T\cdot\grad)w,v)_T$. For nonconforming functions it is not interchangeable with a conservative or skew-symmetric form, even for elementwise divergence-free velocities, because face terms do not cancel. The results below apply to this consistent discretisation; upwind and finite-volume variants have different local matrices.
\end{remark}

For convenience, we set
\begin{align}\label{eq:qbeta}
 q_{ij,T}:=\grad\lambda_i^{\top}\A_T\grad\lambda_j,
 \quad
 \beta_{j,T}:=\bm b_T\cdot\grad\lambda_j.
\end{align}
The local matrix is generally nonsymmetric when $\bm b_T\ne0$.

\begin{lemma}[Exact off-diagonal entry]\label{lem:master}
For $i\ne j$,
\begin{align}\label{eq:master}
 \frac{a_T(\phi_j,\phi_i)}{|T|_d}
 =d^2q_{ij,T}
 -\frac{d}{d+1}\beta_{j,T}
 +c_T\frac{2-d}{(d+1)(d+2)}.
\end{align}
\end{lemma}

\begin{proof}
The diffusion term follows from $\grad\phi_k=-d\grad\lambda_k$. Since $(\bm b_T\cdot\grad)\phi_j=-d\beta_{j,T}$ is constant,
\begin{align*}
 \int_T(\bm b_T\cdot\grad)\phi_j\phi_i\,\diff x
 =-d\beta_{j,T}\frac{|T|_d}{d+1}.
\end{align*}
The reaction term follows from Lemma~\ref{lem:mass}.
\end{proof}

If $\alpha_{ij,T}^{\A}$ denotes the dihedral angle measured in the metric induced by $\A_T^{-1}$, then
\begin{align*}
 \cos\alpha_{ij,T}^{\A}
 =-\frac{q_{ij,T}}{\sqrt{q_{ii,T}q_{jj,T}}}.
\end{align*}
Thus, $q_{ij,T}\le0$ is the usual metric non-obtuse condition. Formula \eqref{eq:master} shows how this geometric quantity is shifted by a directional transport term and, for any $d\ge3$, by reaction.

\section{Exact local \texorpdfstring{$Z$}{Z}-matrix conditions and transport admissibility}\label{sec:localZ}

A real matrix is a $Z$-matrix if all off-diagonal entries are non-positive. We use this condition to describe the local matrix signs.

\begin{theorem}[Exact local $Z$-matrix criterion]\label{thm:localZ}
Under \eqref{eq:coefficients}, the local CR matrix is a $Z$-matrix if and only if
\begin{align}\label{eq:criterion-general}
 d^2q_{ij,T}
 -\frac{d}{d+1}\beta_{j,T}
 +c_T\frac{2-d}{(d+1)(d+2)}\le0
 \quad\forall i\ne j.
\end{align}
Consequently,
\begin{align}
 d=2:&\quad
 4q_{ij,T}-\frac23\beta_{j,T}\le0,
 \label{eq:criterion2d}\\
 d=3:&\quad
 9q_{ij,T}-\frac34\beta_{j,T}-\frac{c_T}{20}\le0.
 \label{eq:criterion3d}
\end{align}
\end{theorem}

\begin{proof}
The assertion follows directly from \eqref{eq:master}.
\end{proof}

For each trial face, we define
\begin{align}\label{eq:Mj}
 M_{j,T}:=\max_{i\ne j}q_{ij,T}.
\end{align}
Then, \eqref{eq:criterion-general} is equivalent to only $d+1$ inequalities,
\begin{align}\label{eq:compressed-criterion}
 \beta_{j,T}\ge \ell_{j,T}(c_T)
 :=d(d+1)M_{j,T}-\frac{d-2}{d(d+2)}c_T,
 \quad j=1,\ldots,d+1.
\end{align}
We use these inequalities below.

\begin{definition}[Admissible transport set]\label{def:BT}
For fixed $T$, $\A_T$, and $c_T$, define
\begin{align}\label{eq:BT}
 \mathcal B_T(c_T)
 :=\left\{\bm b\in\R^d:\
 \bm b\cdot\grad\lambda_j\ge \ell_{j,T}(c_T)
 \quad j=1,\ldots,d+1\right\}.
\end{align}
By \eqref{eq:compressed-criterion}, this is precisely the set of constant transport vectors for which the local CR matrix is a $Z$-matrix.
\end{definition}

\begin{theorem}[Exact transport-admissibility criterion]\label{thm:transport-feasibility}
Set
\begin{align}\label{eq:repair-slack}
 \sigma_T(c_T):=-\sum_{j=1}^{d+1}\ell_{j,T}(c_T).
\end{align}
Then, the admissible transport set \eqref{eq:BT} is non-empty if and only if
\begin{align}\label{eq:transport-feasibility}
 \sigma_T(c_T)\ge0.
\end{align}
More precisely, under the linear isomorphism
\begin{align*}
 \bm b\longmapsto
 (\bm b\cdot\grad\lambda_1,\ldots,
  \bm b\cdot\grad\lambda_{d+1})^{\top}
 \in\left\{\bm\beta\in\R^{d+1}:\sum_j\beta_j=0\right\},
\end{align*}
the set $\mathcal B_T(c_T)$ is the affine image of
\begin{align}\label{eq:slack-simplex}
 \left\{\bm s\in\R^{d+1}:\ s_j\ge0,\quad
 \sum_{j=1}^{d+1} s_j=\sigma_T(c_T)\right\}.
\end{align}
Therefore, $\mathcal B_T(c_T)$ is empty if $\sigma_T(c_T)<0$ and a singleton if $\sigma_T(c_T)=0$. If $\sigma_T(c_T)>0$, it is a translated homothetic copy of the physical element. Fix the vertex $p_1$ and set
\begin{align}\label{eq:edge-matrix}
 E_T:=[p_2-p_1,\ldots,p_{d+1}-p_1],
 \quad
 \bm\ell_T':=(\ell_{2,T},\ldots,\ell_{d+1,T})^{\top},
\end{align}
and define
\begin{align}\label{eq:b0-transport}
 \bm b_T^0:=E_T\bm\ell_T'.
\end{align}
Then,
\begin{align}\label{eq:BT-homothetic}
 \mathcal B_T(c_T)
 =\left\{\bm b_T^0+\sigma_T(c_T)\bm x:\
 \bm x\in\operatorname{conv}\{0,p_2-p_1,\ldots,p_{d+1}-p_1\}\right\}.
\end{align}
Consequently,
\begin{align}\label{eq:BT-volume}
 |\mathcal B_T(c_T)|
 =\sigma_T(c_T)^d |T|_d
 \quad\text{when }\sigma_T(c_T)>0,
\end{align}
where the measure on the left is the $d$-dimensional Lebesgue measure in transport space.

Equivalently,
\begin{align}
 d=2:&\quad
 \mathcal B_T(c_T)\ne\varnothing
 \quad\Longleftrightarrow\quad
 \sum_{j=1}^3M_{j,T}\le0,
 \label{eq:feasible2d}\\
 d\ge3:&\quad
 \mathcal B_T(c_T)\ne\varnothing
 \quad\Longleftrightarrow\quad
 c_T\ge c_{T,\mathrm{geom}}^\star
 :=\frac{d^2(d+2)}{d-2}
 \left(\sum_{j=1}^{d+1}M_{j,T}\right)_+.
 \label{eq:feasible-highd}
\end{align}
\end{theorem}

\begin{proof}
The gradients $\grad\lambda_2,\ldots,\grad\lambda_{d+1}$ form a basis of $\R^d$ and satisfy
$\sum_{j=1}^{d+1}\grad\lambda_j=0$. Thus, the displayed map is an isomorphism from $\R^d$ onto the zero-sum hyperplane. Writing
$\beta_j=\ell_{j,T}+s_j$, the inequalities defining $\mathcal B_T(c_T)$ are equivalent to $s_j\ge0$, while the zero-sum relation is equivalent to $\sum_js_j=\sigma_T(c_T)$. This proves \eqref{eq:slack-simplex} and the empty/singleton/simplex trichotomy.

Assume that $\sigma_T(c_T)\ge0$. It remains to identify the non-empty admissible simplex in physical coordinates. Because
\begin{align*}
 \grad\lambda_{j+1}=E_T^{-\top}e_j,
 \quad j=1,\ldots,d,
\end{align*}
we have
\begin{align*}
 (\beta_2,\ldots,\beta_{d+1})^{\top}=E_T^{-1}\bm b.
\end{align*}
Thus, with $\bm s'=(s_2,\ldots,s_{d+1})^{\top}$,
\begin{align*}
 \bm b=E_T(\bm\ell_T'+\bm s')
 =\bm b_T^0+E_T\bm s'.
\end{align*}
The constraints $s_j\ge0$ and $\sum_{j=1}^{d+1} s_j=\sigma_T$ are equivalent to
\begin{align*}
 \bm s'\in\sigma_T\operatorname{conv}\{0,e_1,\ldots,e_d\}.
\end{align*}
Because
\begin{align*}
 E_T\operatorname{conv}\{0,e_1,\ldots,e_d\}
 =\operatorname{conv}\{0,p_2-p_1,\ldots,p_{d+1}-p_1\},
\end{align*}
this gives \eqref{eq:BT-homothetic}. The volume formula \eqref{eq:BT-volume} follows from $|\det E_T|=d!|T|_d$ and the volume $1/d!$ of the standard simplex. Substitution of \eqref{eq:compressed-criterion} gives \eqref{eq:feasible2d}; for $d\ge3$ it gives \eqref{eq:feasible-highd}.
\end{proof}

Unlike a norm-based P\'eclet restriction, the theorem characterises all admissible constant transport vectors; transport may improve one directed coupling and worsen another, and $\sigma_T(c_T)$ decides whether all $d+1$ constraints can hold simultaneously.

\begin{corollary}[Two dimensions: reaction-neutral local $Z$-matrix condition]\label{cor:2d}
Let $d=2$. The off-diagonal sign condition is independent of $c_T$. For each trial face $F_j$ it is equivalent to
\begin{align}\label{eq:2d-directional}
 \beta_{j,T}\ge 6M_{j,T}.
\end{align}
Thus, transport may improve or deteriorate local $Z$-matrix admissibility according to its direction, but a non-negative reaction coefficient has no effect on the local $Z$-matrix property.
\end{corollary}

The reaction-neutrality of Corollary~\ref{cor:2d} is a purely local statement. Remark~\ref{rem:reaction-global} shows that reaction does affect global inverse positivity.

\begin{corollary}[Reaction threshold in dimensions $d\ge3$]\label{cor:highd}
Let $d\ge3$ and define
\begin{align}\label{eq:cstar-highd}
 c_T^\star(\bm b_T)
 :=\frac{d(d+2)}{d-2}
 \max_{1\le j\le d+1}
 \left(d(d+1)M_{j,T}-\beta_{j,T}\right)_+.
\end{align}
Then, the local CR matrix is a $Z$-matrix if and only if
$c_T\ge c_T^\star(\bm b_T)$. Furthermore,
\begin{align*}
 \min_{\bm b\in\R^d}c_T^\star(\bm b)=c_{T,\mathrm{geom}}^\star,
\end{align*}
where $c_{T,\mathrm{geom}}^\star$ is given by \eqref{eq:feasible-highd}
and depends on $T$ and $\A_T$ but not on the transport.
\end{corollary}

\begin{proof}
Solve \eqref{eq:compressed-criterion} for $c_T$ and take the maximum over $j$. The minimisation identity follows from \cref{thm:transport-feasibility}.
\end{proof}

For $d=3$, \eqref{eq:cstar-highd} gives
\begin{align*}
 c_T^\star(\bm b_T)&=\max_{i\ne j}(180q_{ij,T}-15\beta_{j,T})_+,\\
 c_T^\star(0)&=180\max_{i\ne j}(q_{ij,T})_+.
\end{align*}
The latter is positive precisely for an obtuse angle in the diffusion metric. A positive (negative) $\beta_{j,T}$ lowers (raises) the required reaction coefficient.

For computational use, we define the exact local monotonicity defect
\begin{align}\label{eq:mon-defect}
 \eta_T^{\mathrm{mon}}
 :=\max_{i\ne j}
 \left(
 d^2q_{ij,T}
 -\frac{d}{d+1}\beta_{j,T}
 -c_T\frac{d-2}{(d+1)(d+2)}
 \right)_+.
\end{align}
Then, $\eta_T^{\mathrm{mon}}=0$ if and only if the local element matrix is a $Z$-matrix; the defect refers only to the local off-diagonal signs, not to inverse monotonicity. For $d\ge3$, comparison with \eqref{eq:cstar-highd} gives $\eta_T^{\mathrm{mon}}=\frac{d-2}{(d+1)(d+2)}(c_T^\star(\bm b_T)-c_T)_+$.

\begin{corollary}[Transport-optimised monotonicity defect]\label{cor:eta-opt}
For fixed $T$, $\A_T$, and $c_T$,
\begin{align}\label{eq:eta-opt}
 \min_{\bm b_T\in\R^d}\eta_T^{\mathrm{mon}}
 =\frac{d}{(d+1)^2}\bigl(-\sigma_T(c_T)\bigr)_+.
\end{align}
In particular, the minimum vanishes if and only if
$\mathcal B_T(c_T)\ne\varnothing$.
\end{corollary}

\begin{proof}
By \eqref{eq:master} and \eqref{eq:compressed-criterion},
\begin{align*}
 \max_{i\ne j}\frac{a_T(\phi_j,\phi_i)}{|T|_d}
 =\frac{d}{d+1}\max_j\bigl(\ell_{j,T}(c_T)-\beta_{j,T}\bigr).
\end{align*}
Any zero-sum vector $(\beta_{j,T})_j$ is attained by some $\bm b_T$. Let $\overline\ell_T$ be the mean of the $\ell_{k,T}(c_T)$, so that $\overline\ell_T=-\sigma_T(c_T)/(d+1)$. Then $\max_j(\ell_{j,T}-\beta_{j,T})\ge\overline\ell_T$, with equality for $\beta_{j,T}=\ell_{j,T}(c_T)-\overline\ell_T$, and taking positive parts proves \eqref{eq:eta-opt}.
\end{proof}

\begin{remark}[Right angles in two dimensions]\label{rem:right-angle}
Let $d=2$ and $\A_T=\nu_T I$. If, for $i\ne j$, the angle at the remaining vertex $p_k$, $k\notin\{i,j\}$, is right, then $q_{ij,T}=0$. For that directed coupling, \eqref{eq:master} reduces to
\begin{align*}
 \frac{a_T(\phi_j,\phi_i)}{|T|_2}=-\frac23\beta_{j,T},
\end{align*}
which is independent of $\nu_T$. Thus, increasing isotropic diffusion need not restore the local $Z$-matrix property on a right-angled mesh.
\end{remark}

\begin{remark}[Contrast with conforming $P_1$]\label{rem:p1}
For the conforming barycentric basis, the corresponding off-diagonal entry is
\begin{align}\label{eq:p1-cdr}
 \frac{a_T(\lambda_j,\lambda_i)}{|T|_d}
 =q_{ij,T}
 +\frac{1}{d+1}\beta_{j,T}
 +\frac{c_T}{(d+1)(d+2)}.
\end{align}
The convection terms have opposite signs because the CR trial-function gradient is $-d\grad\lambda_j$, whereas the $\mathbb P^1$ gradient is $\grad\lambda_j$. The off-diagonal reaction contribution is positive for $\mathbb P^1$ in any dimension. Thus, increasing $c_T$ makes the $\mathbb P^1$ sign condition more restrictive \citep{BrandtsKorotovKrizek2008,LuHuangQiu2014}; for CR it has no effect in two dimensions and relaxes the condition when $d\ge3$.
\end{remark}

For later use, note the exact local row sum
\begin{align}\label{eq:rowsum}
 \sum_{j=1}^{d+1} a_T(\phi_j,\phi_i)
 =a_T(1,\phi_i)
 =c_T\frac{|T|_d}{d+1}\ge0.
\end{align}
Neither diffusion nor convection contributes to \eqref{eq:rowsum}.

\section{From local signs to a degree-of-freedom maximum principle}\label{sec:DMP}

Let $\mathsf A$ be the matrix obtained by assembling \eqref{eq:local-bilinear}, and partition it according to interior and boundary face unknowns. Because two distinct faces of a conforming simplicial mesh occur together in at most one element, a positive local off-diagonal entry cannot be cancelled by another element. Thus, \cref{thm:localZ} gives an exact local test for the sign of any assembled off-diagonal coupling.

A nonsingular matrix with an entrywise non-negative inverse is called inverse positive, or inverse monotone. To establish inverse positivity of the resulting $Z$-matrix, we use a standard graph condition.

\begin{assumption}[Weakly chained diagonal dominance]\label{ass:connectivity}
After the Dirichlet face unknowns have been removed, any interior row $i_0$ which is not strictly diagonally dominant can be connected to a strictly diagonally dominant interior row $i_m$ through a directed chain $i_0\to\cdots\to i_m$ with $a_{i_k i_{k+1}}\ne0$.
\end{assumption}

This condition can be checked from the sparsity graph of the assembled matrix.

\begin{proposition}[Global $M$-matrix property]\label{prop:Mmatrix}
Suppose the local criterion \eqref{eq:criterion-general} holds on all elements and Assumption~\ref{ass:connectivity} is satisfied. Then, the interior matrix $\mathsf A_{II}$ is a nonsingular $M$-matrix. In particular,
\begin{align*}
 \mathsf A_{II}^{-1}\ge0
\end{align*}
entrywise.
\end{proposition}

\begin{proof}
The assembled matrix is a $Z$-matrix and has non-negative full row sums by \eqref{eq:rowsum}. Removing boundary columns can only increase the interior row sums, so $\mathsf A_{II}$ is weakly diagonally dominant. Assumption~\ref{ass:connectivity} excludes a zero diagonal row and makes the matrix weakly chained diagonally dominant; hence it is a nonsingular $M$-matrix \citep{BermanPlemmons1994}.
\end{proof}

Let $\phi_F\in V_h^{\CR}$ be the global CR basis function associated with a face $F$, characterised by $|G|_{d-1}^{-1}\int_G\phi_F\,\diff s=\delta_{FG}$. Because $\phi_F$ changes sign, $f\le0$ need not imply $(f,\phi_F)\le0$. We therefore use the elementwise mean $\PiZero f$ in the discrete right-hand side. For prescribed boundary face values $\{g_F\}_{F\in\F_h^{\partial}}$, find $u_h\in V_{h,g}^{\CR}$ such that
\begin{align}\label{eq:scheme}
 a_h(u_h,v_h)=(\PiZero f,v_h)
 \quad\forall v_h\in V_{h,0}^{\CR},
\end{align}
where $a_h$ is assembled from \eqref{eq:local-bilinear}. From \eqref{eq:phi-mean-new},
\begin{align}\label{eq:source-sign}
 (\PiZero f,\phi_F)
 =\sum_{T\supset F}\frac{|T|_d}{d+1}(\PiZero f)|_T.
\end{align}
Thus, $f\le0$ gives a componentwise non-positive source vector.

\begin{remark}[Consistency of the projected load]\label{rem:projected-load}
The projection costs at most first order, uniformly in the element shapes: since $(f-\PiZero f,1)_T=0$ and $|v_h-(v_h)_T|\le h_T|\grad(v_h|_T)|$ on $T$, we have $|(f-\PiZero f,v_h)|\le h_{\max}\|f\|_{L^2(\Omega)}\|\grad_hv_h\|_{L^2(\Omega)}$ for all $v_h\in V_h^{\CR}$, with a constant independent of the element aspect ratios.
\end{remark}

\begin{theorem}[Degree-of-freedom discrete maximum principle]\label{thm:DMP}
Assume that $\mathsf A_{II}^{-1}\ge0$ and $-\mathsf A_{II}^{-1}\mathsf A_{IB}\ge0$ entrywise; under the hypotheses of Proposition~\ref{prop:Mmatrix} both hold, since then $\mathsf A_{IB}\le0$. Let $u_h\in V_{h,g}^{\CR}$ solve \eqref{eq:scheme} and put
\begin{align*}
 U_{\max}:=\max\{0,\max_{F\in\F_h^{\partial}}g_F\}.
\end{align*}
If $f\le0$ almost everywhere, then
\begin{align}\label{eq:DMP}
 \max_{F\in\F_h^{\mathrm i}}u_F\le U_{\max}
 \quad\text{and}\quad
 \frac1{|T|_d}\int_Tu_h\,\diff x\le U_{\max}
 \quad\forall T\in\T_h.
\end{align}
If $f=0$ and $0\le g_F\le1$ on all boundary faces, then $0\le u_F\le1$ for all faces.
\end{theorem}

\begin{proof}
Let $\bm\zeta_I:=\mathsf A_{II}\bm1_I+\mathsf A_{IB}\bm1_B\ge0$ be the full interior row sums from \eqref{eq:rowsum}. Because $\bm f_I\le0$,
\begin{align*}
 \bm U_I-U_{\max}\bm1_I
 =\mathsf A_{II}^{-1}\bigl(\bm f_I-U_{\max}\bm\zeta_I\bigr)
 +\bigl(-\mathsf A_{II}^{-1}\mathsf A_{IB}\bigr)\bigl(\bm G_B-U_{\max}\bm1_B\bigr)\le0.
\end{align*}
The identity $|T|_d^{-1}\int_Tu_h\,\diff x=(d+1)^{-1}\sum_{F\subset\partial T}u_F$ gives the cell-average bound. For $f=0$, the lower bound follows by applying the upper bound to $-u_h$.
\end{proof}

\section{Local admissibility in two dimensions: an angle condition}\label{sec:semireg}

The semi-regular condition allows anisotropic elements with large aspect ratios and is used in interpolation estimates and nonconforming finite element analysis \citep{IshizakaKobayashiTsuchiya2021General,IshizakaKobayashiTsuchiya2021CRRT,IshizakaKobayashiTsuchiya2023}. For $T \in \mathbb{T}_h$,  we denote by $L_i$ edges of the simplex $T$. We define the new parameter $H_{T}$ as
\begin{align}
 H_T&:=\frac{h_T^2}{|T|_2}\min_{1\le i\le3}|L_i|
 \quad\text{if $d=2$},\quad
 H_T:=\frac{h_T^2}{|T|_3}
 \min_{\substack{1\le i,j\le6\\i\ne j}}|L_i|\,|L_j|
 \quad\text{if $d=3$}.\label{eq:HT-new}
\end{align}
Uniform boundedness of $H_T/h_T$ is the semi-regular condition and is equivalent to the maximum-angle condition; see \citep{IshizakaKobayashiSuzukiTsuchiya2021,IshizakaKobayashiTsuchiya2023}. The following theorem shows that, in two dimensions, local admissibility is governed by a different angle condition.

\begin{theorem}[Angle form of the two-dimensional admissibility test]\label{thm:angle-form}
Let $d=2$, let $\widehat T:=\A_T^{-1/2}T$, and let $\widehat\alpha_{\max}\ge\widehat\alpha_{\mathrm{mid}}\ge\widehat\alpha_{\min}$ be the angles of $\widehat T$, that is, the angles of $T$ measured in the metric induced by $\A_T^{-1}$. Then, for any $c_T\ge0$,
\begin{align}\label{eq:sigma-angles}
 \sigma_T(c_T)
 =\frac{3}{|\widehat T|_2}
 \bigl(2\cot\widehat\alpha_{\max}+\cot\widehat\alpha_{\mathrm{mid}}\bigr),
 \quad
 |\widehat T|_2=\frac{|T|_2}{\sqrt{\det\A_T}}.
\end{align}
Consequently,
\begin{align}\label{eq:angle-test}
 \mathcal B_T(c_T)\ne\varnothing
 \quad\Longleftrightarrow\quad
 2\cot\widehat\alpha_{\max}+\cot\widehat\alpha_{\mathrm{mid}}\ge0.
\end{align}
\end{theorem}

\begin{proof}
Let $\widehat\lambda_i$ be the barycentric coordinates of $\widehat T$, so that $\widehat\lambda_i(\widehat x)=\lambda_i(\A_T^{1/2}\widehat x)$. Then, $\widehat\grad\widehat\lambda_i=\A_T^{1/2}\grad\lambda_i$, and therefore $q_{ij,T}=\widehat\grad\widehat\lambda_i\cdot\widehat\grad\widehat\lambda_j$. It thus suffices to consider $\A_T=I$ and $T=\widehat T$. Let $\alpha_k$ be the angle at $p_k$ and $\{i,j,k\}=\{1,2,3\}$. Because $\grad\lambda_i=-\bm n_i/h_i$, $h_i=2|T|_2/|F_i|_1$, $\bm n_i\cdot\bm n_j=-\cos\alpha_k$, and $|F_i|_1|F_j|_1\sin\alpha_k=2|T|_2$,
\begin{align*}
 q_{ij,T}=-\frac{\cot\alpha_k}{2|T|_2}.
\end{align*}
Therefore, $M_{j,T}=-(2|T|_2)^{-1}\min_{k\ne j}\cot\alpha_k$. Because $\cot$ is decreasing on $(0,\pi)$, the minimum equals $\cot\alpha_{\max}$ for the two indices $j$ not attaining the largest angle, and $\cot\alpha_{\mathrm{mid}}$ for the remaining index. Therefore,
$\sum_jM_{j,T}=-(2|T|_2)^{-1}(2\cot\alpha_{\max}+\cot\alpha_{\mathrm{mid}})$. Because $\sigma_T(c_T)=-6\sum_jM_{j,T}$ for $d=2$, \eqref{eq:sigma-angles} follows, and \eqref{eq:angle-test} follows from Theorem~\ref{thm:transport-feasibility}.
\end{proof}

\begin{remark}[Balance of the acute angles]\label{rem:angle-balance}
The test \eqref{eq:angle-test} depends only on the shape of $\widehat T$. It holds for any triangle which is non-obtuse in the diffusion metric. For an obtuse $\widehat T$, it requires $\cot\widehat\alpha_{\mathrm{mid}}\ge2|\cot\widehat\alpha_{\max}|$; that is, the two acute angles must be balanced. Any isosceles $\widehat T$ whose apex angle is the largest angle is admissible, however close that angle is to $\pi$: with base angle $\widehat\beta$, \eqref{eq:sigma-angles} gives $\sigma_T=3\tan\widehat\beta/|\widehat T|_2>0$. Conversely, for a fixed obtuse $\widehat\alpha_{\max}$, admissibility fails as soon as $\widehat\alpha_{\mathrm{mid}}>\operatorname{arccot}(2|\cot\widehat\alpha_{\max}|)$. Neither the maximum-angle condition nor shape regularity controls this balance, and neither implies the sign condition \eqref{eq:criterion-general}, which also depends on the coefficients.
\end{remark}

\subsection{A semi-regular family with an empty admissible transport set}

Consider the one-parameter family
\begin{align}\label{eq:T2}
 T_\varepsilon^{(2)}
 :=\operatorname{conv}\{(0,0)^{\top},(1,0)^{\top},(-\varepsilon,\varepsilon)^{\top}\},
 \quad0<\varepsilon\le\frac12.
\end{align}
Because $h_T=\sqrt{1+2\varepsilon+2\varepsilon^2}$, $|T_\varepsilon^{(2)}|_2=\varepsilon/2$, and the shortest edge has length $\sqrt2\,\varepsilon$,
\begin{align}\label{eq:HT-2d-family}
 \frac{H_T}{h_T}
 =2\sqrt2\,h_T\in(2\sqrt2,2\sqrt5]
 \quad(0<\varepsilon\le\tfrac12),
\end{align}
so the semi-regular ratio is uniformly bounded although the aspect ratio tends to infinity as $\varepsilon\to0$.

For $\A=I$, the largest angle is $3\pi/4$ at $p_1$, and the angle at $p_3$ has cotangent $1+2\varepsilon$; for $0<\varepsilon<1/2$ it is the middle angle. Theorem~\ref{thm:angle-form} therefore gives
\begin{align}\label{eq:sumM-2d}
 \sigma_T=\frac{6}{\varepsilon}\bigl(\cot\alpha_{\mathrm{mid}}-2\bigr)=12-\frac{6}{\varepsilon}<0
 \quad(0<\varepsilon<\tfrac12).
\end{align}

\begin{corollary}[A semi-regular family which cannot be repaired by transport]\label{thm:2dfamily}
Let $T_\varepsilon^{(2)}$ be given by \eqref{eq:T2} with
$0<\varepsilon<1/2$. Then,
\begin{align}\label{eq:BT-empty-2d}
 \mathcal B_{T_\varepsilon^{(2)}}(c)=\varnothing
 \quad\text{for any }c\ge0,
 \quad
 \min_{\bm b_T\in\R^2}\eta_T^{\mathrm{mon}}
 =\frac43\left(\frac1\varepsilon-2\right).
\end{align}
In other words, no constant transport vector and no non-negative reaction coefficient can make the consistent local CR matrix a $Z$-matrix, although the family is uniformly semi-regular, and the transport-optimised defect diverges like $\varepsilon^{-1}$.
\end{corollary}

\begin{proof}
The family is uniformly semi-regular by \eqref{eq:HT-2d-family}. Because $\sigma_T$ does not depend on $c$ for $d=2$, \eqref{eq:sumM-2d} and Theorem~\ref{thm:transport-feasibility} give the first statement in \eqref{eq:BT-empty-2d} for any $c\ge0$. The second follows from Corollary~\ref{cor:eta-opt}.
\end{proof}

The conclusion does not depend on taking $\varepsilon\to0$: any fixed $0<\varepsilon<1/2$ gives an empty admissible set, including shape-regular triangles such as $\varepsilon=1/4$. The obstruction is the imbalance of the acute angles; anisotropy only makes the minimal sign violation unbounded. The example concerns local matrix signs, not anisotropic approximation estimates.

\section{Global inverse positivity beyond local \texorpdfstring{$Z$}{Z}-matrix conditions}\label{sec:global}

A local $Z$-matrix condition is not necessary for the assembled matrix to be inverse positive; see, e.g., \citealp{Lorenz1977,LiZhang2020} for general matrix arguments. We first give a criterion based on eliminating one shared face from each pair of elements. Rectangles are then treated as a class for which the criterion has a sharp closed form.

\subsection{A condensation criterion on paired simplicial meshes}\label{subsec:paired}

Assume that the element adjacency graph of $\T_h$ is connected and that the elements can be partitioned into pairs
$K=T_K^+\cup T_K^-$, where $T_K^+$ and $T_K^-$ share an interior face $D_K$. Every element belongs to exactly one pair. Let $\mathcal P_h$ be the resulting pair partition, let $D:=\{D_K:K\in\mathcal P_h\}$, and let $E:=\F_h\setminus D$. Each pair has $2d$ retained faces, with $d$ belonging to each element. In two dimensions, these are the four outer edges of a possibly non-convex quadrilateral. No condition on the number of retained faces shared by two distinct pairs is imposed.

Assemble the two element matrices of a pair, order its retained faces before $D_K$, and write
\begin{align}\label{eq:paired-block}
 \mathsf A_K=
 \begin{pmatrix}C_K&\bm\mu_K\\ \bm\kappa_K^{\top}&\omega_K\end{pmatrix},
 \quad
 S_K:=C_K-\bm\mu_K\omega_K^{-1}\bm\kappa_K^{\top}.
\end{align}
All entries are obtained from the local bilinear form \eqref{eq:local-bilinear}. In particular, no modified flux or stabilisation is introduced.

\begin{theorem}[Inverse positivity on a paired simplicial mesh]\label{thm:paired-inverse}
Let the pair partition above satisfy \eqref{eq:coefficients}. Suppose that, for any $K\in\mathcal P_h$,
\begin{align}\label{eq:paired-test}
 \omega_K>0,\quad \bm\mu_K<0,\quad \bm\kappa_K<0,
 \quad (S_K)_{ij}\le0\quad(i\ne j),
\end{align}
where vector inequalities are entrywise. Then, the unstabilised interior CR matrix and its Dirichlet solution operator satisfy
\begin{align}\label{eq:inverse-positive-paired}
 \mathsf A_{II}^{-1}\ge0,
 \quad -\mathsf A_{II}^{-1}\mathsf A_{IB}\ge0
\end{align}
entrywise. The original matrix need not be a $Z$-matrix.
\end{theorem}

\begin{proof}
The local row sums in \eqref{eq:rowsum} give $\mathsf A_K\bm1=(\bm\zeta_{o,K}^{\top},\zeta_{D,K})^{\top}\ge0$. Consequently,
\begin{align}\label{eq:paired-rowsum}
 S_K\bm1=\bm\zeta_{o,K}-\bm\mu_K\omega_K^{-1}\zeta_{D,K}\ge0.
\end{align}
For a retained face $i$ of $T_K^+$ and a retained face $j$ of $T_K^-$, the original entry $(C_K)_{ij}$ is zero, because these two faces do not occur together in either element. Therefore, $(S_K)_{ij}=-(\mu_K)_i(\kappa_K)_j/\omega_K<0$, and the same holds with $i$ and $j$ interchanged. The directed graph of negative off-diagonal entries thus contains both directions between the two groups of $d$ retained faces. It is strongly connected, regardless of the signs or zeros of couplings within either group.

No element contains two faces of $D$, so $\mathsf A_{DD}$ is positive diagonal. The global Schur complement $\mathsf S:=\mathsf A_{EE}-\mathsf A_{ED}\mathsf A_{DD}^{-1}\mathsf A_{DE}$ is the assembly of the $S_K$. It is a $Z$-matrix with $\mathsf S\bm1\ge0$. The negative cross-group entries also imply positive diagonal entries. Any strictly negative local coupling remains strictly negative after assembly, because all other contributions to that off-diagonal entry are non-positive. This argument also applies when two pairs share several retained faces.

Contracting each pair in the connected element adjacency graph gives a connected pair adjacency graph. Each pair graph is strongly connected, and adjacent pairs have a retained face in common. Their union is therefore strongly connected on $E$. Since all eliminated faces are interior, the boundary faces $E_B:=\F_h^{\partial}$ remain in $E$. We set $E_I:=E\setminus E_B$. If $E_I$ is empty, then $\mathsf A_{II}=\mathsf A_{DD}$ and both assertions follow from $\mathsf A_{DD}^{-1}\ge0$ and $\mathsf A_{DE_B}\le0$. Otherwise, from any retained interior face choose a directed path whose final face is its first boundary face. The last interior row $i$ on this path satisfies
\begin{align*}
 (\mathsf S_{E_IE_I}\bm1)_i
 =(\mathsf S\bm1)_i-\sum_{j\in E_B}\mathsf S_{ij}>0.
\end{align*}
All rows of $\mathsf S_{E_IE_I}$ have non-negative sums, and any row has an interior path to such a strictly dominant row. Thus $\mathsf S_{E_IE_I}$ is a weakly chained diagonally dominant $Z$-matrix with positive diagonal entries. It is a nonsingular $M$-matrix \citep{BermanPlemmons1994,AzimzadehForsyth2016}.

We write $X:=\mathsf S_{E_IE_I}^{-1}$, $W:=\mathsf A_{DD}^{-1}$,
$M:=\mathsf A_{E_ID}$, and $N:=\mathsf A_{DE_I}$. Because $X,W\ge0$ and $M,N\le0$, the block inverse is entrywise non-negative:
\begin{align*}
 \mathsf A_{II}^{-1}=
 \begin{pmatrix}
 X&-XMW\\
 -WNX&W+WNXMW
 \end{pmatrix}\ge0.
\end{align*}
For non-negative boundary data $\bm G$, elimination gives
\begin{align*}
 \bm U_{E_I}&=-\mathsf S_{E_IE_I}^{-1}\mathsf S_{E_IE_B}\bm G\ge0,\\
 \bm U_D&=-\mathsf A_{DD}^{-1}
 (\mathsf A_{DE_I}\bm U_{E_I}+\mathsf A_{DE_B}\bm G)\ge0.
\end{align*}
Here, $\mathsf S_{E_IE_B}\le0$ and $\mathsf A_{DE}\le0$ by the local tests. This proves the second inequality in \eqref{eq:inverse-positive-paired}.
\end{proof}

\begin{remark}[The finite local test and its scope]\label{rem:paired-scope}
Under the strict coupling conditions in \eqref{eq:paired-test}, only the within-element inequalities $\omega_K(C_K)_{ij}\le(\mu_K)_i(\kappa_K)_j$, $i\ne j$, remain to be checked; there are four in two dimensions. A $Z$-matrix Schur complement alone provides neither the elimination-block signs nor boundary reachability. Non-strict coupling conditions suffice if the assembled interior Schur complement satisfies Assumption~\ref{ass:connectivity}. The existence of the pairing is an assumption: a pairing is a perfect matching of the element adjacency graph, so it requires an even number of elements. It exists, for instance, for triangulations obtained by splitting quadrilaterals, and in general it can be computed by standard matching algorithms.
\end{remark}

\subsection{The sharp rectangular threshold}\label{subsec:rectangular}

Let $\mathcal Q_h$ be any tensor-product partition of a rectangle into rectangles $K$ of width $h_{x,K}>0$ and height $h_{y,K}>0$. Divide each $K$ into two triangles by either diagonal, chosen independently from cell to cell. On both triangles $T$ of a fixed $K$, assume
\begin{align}\label{eq:rect-coeff}
 \A_T=\operatorname{diag}(\nu_{x,K},\nu_{y,K}),\quad
 \bm b_T=(B_T,0)^{\top},\quad
 |B_T|\le\overline B_K,\quad
 0\le c_T\le\overline c_K,
\end{align}
where $\nu_{x,K},\nu_{y,K}>0$ are constant on $K$ and may jump across cell interfaces, while $B_T$ and $c_T$ may differ between the two triangles of $K$. We set
\begin{align}\label{eq:Pe-star}
 r_K:=\frac{h_{y,K}}{h_{x,K}},\quad
 \rho_K:=r_K\sqrt{\frac{\nu_{x,K}}{\nu_{y,K}}},\quad
 P_K:=\frac{h_{x,K}\overline B_K}{\nu_{x,K}},\quad
 \gamma_K:=\frac{\overline c_K h_{y,K}^2}{\nu_{y,K}},
\end{align}
and, for $\rho>0$ and $\gamma\ge0$,
\begin{align}\label{eq:Pstar-def}
 P_\star(\rho,\gamma):=\frac{72}{18+6\rho^2+\gamma+\sqrt{(18+6\rho^2+\gamma)^2+144\rho^2}}.
\end{align}
The parameter $\rho_K$ is the aspect ratio after rescaling by the diffusion tensor. It depends on both the cell dimensions and the relative diffusion coefficients. The reaction number $\gamma_K$ compares reaction with diffusion across the cell height. The number $P_\star(\rho,\gamma)$ is the positive root of
\begin{align}\label{eq:Pe-polynomial}
 \pi_{\rho,\gamma}(P):=\rho^2P^2+(18+6\rho^2+\gamma)P-36.
\end{align}
Without reaction, $P_\star(\rho,0)=12/(3+\rho^2+\sqrt{9+10\rho^2+\rho^4})$. Because $\pi_{\rho,\gamma}$ is increasing in $P\ge0$ and in $\gamma$, and since $\pi_{\rho,0}(2)=16\rho^2>0$ and $\pi_{\rho,0}(6/\rho^2)=144/\rho^2>0$,
\begin{align}\label{eq:Pe-sign-aux}
 0<P_\star(\rho,\gamma)\le P_\star(\rho,0)<\min\{2,6/\rho^2\}.
\end{align}
Furthermore, $P_\star(\rho,\gamma)$ is decreasing in $\gamma$, and $P_\star(\rho,\gamma)\sim36/\gamma$ as $\gamma\to\infty$.

\begin{lemma}[Exact cell-diagonal condensation]\label{lem:cell-condensation}
For a cell $K$, order the four outer CR face unknowns before its diagonal-face unknown and write the local two-triangle matrix as
\begin{align*}
 \mathsf A_K=\begin{pmatrix}C_K&\bm\mu_K\\ \bm\kappa_K^{\top}&\omega_K\end{pmatrix}.
\end{align*}
Let $T_R$ and $T_L$ be the triangles adjoining the right and left vertical sides $F_R$ and $F_L$ of $K$, and let $F_h$ and $F_o$ be the horizontal sides of $T_R$ and $T_L$, respectively. If $P_K\le P_\star(\rho_K,\gamma_K)$, then $\omega_K>0$, $\bm\mu_K<0$, and $\bm\kappa_K<0$ entrywise. The condensed matrix
\begin{align}\label{eq:cell-Schur}
 S_K:=C_K-\bm\mu_K\omega_K^{-1}\bm\kappa_K^{\top}
\end{align}
is a $Z$-matrix with $S_K\bm1\ge0$, and $S_K\bm1=0$ if $c_T=0$ on $K$. All off-diagonal entries of $S_K$ are strictly negative, except possibly $(S_K)_{F_h,F_R}$ and $(S_K)_{F_o,F_L}$.
\end{lemma}

\begin{proof}
Omit the subscript $K$ and put
\begin{align*}
 p_R&:=\frac{h_xB_{T_R}}{\nu_x},\quad p_L:=\frac{h_xB_{T_L}}{\nu_x},\\
 \overline\gamma&:=\frac{(c_{T_R}+c_{T_L})h_y^2}{2\nu_y}\le\gamma,\quad
 \delta:=12(1+\rho^2)+\rho^2(p_L-p_R).
\end{align*}
By \eqref{eq:rect-coeff} and \eqref{eq:Pe-sign-aux}, $|p_R|,|p_L|\le P_K<\min\{2,6/\rho^2\}$; in particular $\delta>12\rho^2>0$. Direct integration of the two CR element matrices by Lemmas~\ref{lem:mass} and \ref{lem:master} gives
\begin{align*}
 \omega=\frac{\nu_y}{3r}\,(\delta+\overline\gamma)>0.
\end{align*}
In the order $F_L$, $F_R$, $F_h$, $F_o$,
\begin{align*}
 \bm\mu&=\frac13\Bigl(\nu_xr(p_L-6),\ -\nu_xr(p_R+6),\ -\frac{\nu_y}{r}(\rho^2p_R+6),\ \frac{\nu_y}{r}(\rho^2p_L-6)\Bigr)^{\top},\\
 \bm\kappa&=\frac13\Bigl(-\nu_xr(p_L+6),\ \nu_xr(p_R-6),\ -\frac{6\nu_y}{r},\ -\frac{6\nu_y}{r}\Bigr)^{\top},
\end{align*}
for either choice of the diagonal. All components are strictly negative because $|p_R|$ and $|p_L|$ are smaller than $\min\{6,6/\rho^2\}$.

The faces $F_R$ and $F_h$ belong to $T_R$, and $F_L$ and $F_o$ belong to $T_L$; faces in different triangles are not coupled, and reaction contributes only diagonal entries because the two-dimensional CR mass matrix is diagonal. In $T_R$, the sides $F_R$ and $F_h$ meet at a right angle, so the corresponding $q_{ij,T}$ vanishes, and the trial function of $F_h$ has a vertical gradient, so horizontal transport does not contribute in column $F_h$. The same holds in $T_L$. By \eqref{eq:master}, the only possibly non-zero off-diagonal entries of $C$ are
\begin{align}\label{eq:cell-right-angle}
 C_{F_h,F_R}=\frac{B_{T_R}h_y}{3}=\frac{\nu_xr}{3}\,p_R,
 \quad
 C_{F_o,F_L}=-\frac{B_{T_L}h_y}{3}=-\frac{\nu_xr}{3}\,p_L.
\end{align}
Because $\mu_i\kappa_j>0$ and $\omega>0$, any off-diagonal entry $S_{ij}=C_{ij}-\mu_i\kappa_j/\omega$ with $C_{ij}\le0$ is strictly negative. This covers all off-diagonal pairs except $(F_h,F_R)$ and $(F_o,F_L)$, for which
\begin{align}\label{eq:dangerous-Schur}
 S_{F_h,F_R}
 =\frac{\nu_xr}{3(\delta+\overline\gamma)}\,\pi^+,
 \quad
 S_{F_o,F_L}
 =\frac{\nu_xr}{3(\delta+\overline\gamma)}\,\pi^-,
\end{align}
with
\begin{align*}
 \pi^+&:=\rho^2p_Rp_L+(18+6\rho^2+\overline\gamma)p_R-36,\\
 \pi^-&:=\rho^2p_Rp_L-(18+6\rho^2+\overline\gamma)p_L-36.
\end{align*}
We set $L:=18+6\rho^2+\overline\gamma>0$. On the square $|p_R|,|p_L|\le P_K$, each expression is bounded above by $\rho^2P_K^2+LP_K-36$: use $p_Rp_L\le P_K^2$, $p_R\le P_K$ for $\pi^+$, and $-p_L\le P_K$ for $\pi^-$. The bounds are attained at $(p_R,p_L)=(P_K,P_K)$ for $\pi^+$ and $(-P_K,-P_K)$ for $\pi^-$. Thus,
\begin{align*}
 \max_{|p_R|,|p_L|\le P_K}\pi^{\pm}
 =\pi_{\rho,\overline\gamma}(P_K)
 \le\pi_{\rho,\gamma}(P_K)\le0.
\end{align*}
Both entries in \eqref{eq:dangerous-Schur} are therefore non-positive.

Finally, by \eqref{eq:rowsum} the cell matrix has non-negative row sums $(\bm\zeta_o^{\top},\zeta_D)^{\top}$, which vanish if $c_T=0$ on $K$. Because $C\bm1+\bm\mu=\bm\zeta_o$ and $\bm\kappa^{\top}\bm1+\omega=\zeta_D$,
\begin{align*}
 S\bm1=\bm\zeta_o-\bm\mu\,\omega^{-1}\zeta_D\ge0,
\end{align*}
with equality if $c_T=0$ on $K$.
\end{proof}

The bound in Lemma~\ref{lem:cell-condensation} is sharp for the condensed cell matrix. If $P_K>P_\star(\rho_K,\gamma_K)$, the choice $c_T=\overline c_K$ and $p_R=p_L=P_K$ gives $\pi^+=\pi_{\rho_K,\gamma_K}(P_K)>0$, so that $(S_K)_{F_h,F_R}>0$ in \eqref{eq:dangerous-Schur}.

\begin{theorem}[Inverse positivity for aligned tensor diffusion]\label{thm:inverse-monotonicity}
Assume \eqref{eq:rect-coeff} on the rectangular partition and
\begin{align}\label{eq:Pe-condition}
 P_K\le P_\star(\rho_K,\gamma_K)\quad\forall K\in\mathcal Q_h.
\end{align}
After eliminating the Dirichlet boundary face unknowns, the unstabilised CR matrix satisfies
\begin{align}\label{eq:inverse-positive-rect}
 \mathsf A_{II}^{-1}\ge0
 \quad\text{and}\quad
 -\mathsf A_{II}^{-1}\mathsf A_{IB}\ge0
\end{align}
entrywise. Positive off-diagonal entries of $\mathsf A_{II}$ and $\mathsf A_{IB}$ are permitted.
\end{theorem}

\begin{proof}
Pair the two triangles in each rectangle. Lemma~\ref{lem:cell-condensation} gives all local tests in \eqref{eq:paired-test}, and the rectangular pair adjacency graph is connected. Theorem~\ref{thm:paired-inverse} gives \eqref{eq:inverse-positive-rect}, including equality in \eqref{eq:Pe-condition}. The original CR matrix may nevertheless have positive off-diagonal entries: if $B_{T_R}>0$, then \eqref{eq:cell-right-angle} gives the coupling $B_{T_R}h_{y,K}/3>0$ in row $F_h$ and column $F_R$. It belongs to $\mathsf A_{II}$ if both faces are interior and to $\mathsf A_{IB}$ if $F_h$ is interior and $F_R\subset\partial\Omega$.
\end{proof}

Consequently, under the assumptions of Theorem~\ref{thm:paired-inverse} or Theorem~\ref{thm:inverse-monotonicity}, the maximum principles of Theorem~\ref{thm:DMP} hold for the unstabilised scheme, although the matrix need not be a $Z$-matrix.

\begin{remark}[Inverse positivity of $\mathsf A_{II}$ alone]\label{rem:AII-alone}
For a $Z$-matrix, $\mathsf A_{IB}\le0$ and the second inequality in \eqref{eq:inverse-positive-rect} follows from the first. Otherwise the implication fails: in Section~\ref{sec:numerics} there is a range of $\nu$ with $\mathsf A_{II}^{-1}\ge0$ in which boundary data in $\{0,1\}$ produce an interior face value larger than one.
\end{remark}

\begin{theorem}[Sharpness for global inverse positivity]\label{thm:global-sharp}
Fix $\rho>0$ and $\gamma\ge0$. The bound $P\le P_\star(\rho,\gamma)$ is the largest bound that guarantees inverse positivity for every rectangular CR triangulation and all coefficients satisfying \eqref{eq:rect-coeff} with $\rho_K=\rho$, $\gamma_K=\gamma$, and $P_K\le P$. For any $P>P_\star(\rho,\gamma)$, a four-cell rectangular triangulation with constant coefficients can be chosen with $P_K\le P$ such that $\mathsf A_{II}^{-1}$ has a negative entry. On the same triangulation, zero forcing and boundary face values in $\{0,1\}$ yield a negative interior face value.
\end{theorem}

\begin{proof}
Sufficiency, including equality, follows from Theorem~\ref{thm:inverse-monotonicity}. To prove necessity of the uniform bound, let $\tau:=\rho^{-2}$ and divide $\Omega=(0,2)^2$ into four unit squares. Triangulate the bottom-left and top-right cells along the diagonal connecting the bottom-right to the top-left vertex of each cell, and the other two along the diagonal connecting the bottom-left to the top-right vertex. Set the constant coefficients to
\begin{align*}
 \A=\operatorname{diag}(1,\tau),\quad
 \bm b=(p,0)^{\top},\quad c=\gamma\tau,
\end{align*}
where $P_\star(\rho,\gamma)<p<\min\{P,2\}$; this choice is possible by \eqref{eq:Pe-sign-aux}. Then, $\rho_K=\rho$, $\gamma_K=\gamma$, and $P_K=p$. The four interior grid-edge unknowns are ordered as $\mathrm V_0,\mathrm V_1,\mathrm H_0,\mathrm H_1$: $\mathrm V_0,\mathrm V_1$ are the lower and upper halves of the central vertical line, while $\mathrm H_0,\mathrm H_1$ are the left and right halves of the central horizontal line. The four cell diagonals are interior unknowns.

Eliminating the diagonal unknowns gives a four-by-four Schur complement $\mathsf S_{II}$, whose row and column order is $(\mathrm V_0,\mathrm V_1,\mathrm H_0,\mathrm H_1)$. Direct integration of the CR element matrices gives, with $m:=c+12\tau+12$ and
\begin{align}\label{eq:checker-Pi}
 \Pi(p):=p^2+(18\tau+6+c)p-36\tau=\tau\,\pi_{\rho,\gamma}(p),
\end{align}
the matrix
\begin{align}\label{eq:checkerboard-S}
 \mathsf S_{II}=\begin{pmatrix}
 s_1&0&s_2&s_3\\
 0&s_1&s_2&s_3\\
 s_4&s_4&s_6&0\\
 s_5&s_5&0&s_7
 \end{pmatrix},
\end{align}
where
\begin{align*}
 s_1&=\frac{c^2+12c\tau+24c+2p^2+144\tau+72}{3m}, \\
 s_2&=-\frac{2\tau(p+6)}{m}, \quad
 s_3=\frac{2\tau(p-6)}{m}, \quad s_4=\frac{\Pi(p)}{3m},\\
 s_5&=\frac{p^2-(18\tau+6+c)p-36\tau}{3m},\\
 s_{6,7}&=\frac{c^2+24c\tau+12c\mp12p\tau+72\tau^2+144\tau}{3m},
\end{align*}
with the upper sign for $s_6$. Expanding along the first two rows,
\begin{align}\label{eq:checker-det}
 \det\mathsf S_{II}=s_1D_2,
 \quad
 D_2:=s_1s_6s_7-2(s_3s_5s_6+s_2s_4s_7)=\frac{Q(p,\tau,c)}{27m^2},
\end{align}
where
\begin{align*}
 Q(p,\tau,c)
 &=c^5+(48\tau+36)c^4+(2p^2+720\tau^2+1440\tau+360)c^3\\
 &\quad+\bigl((96\tau+24)p^2+3456\tau^3+17280\tau^2+11232\tau+864\bigr)c^2\\
 &\quad+\bigl((1152\tau^2+864\tau)p^2+5184\tau^4+62208\tau^3+98496\tau^2+20736\tau\bigr)c\\
 &\quad+3456\tau^2(\tau+2)(p^2+18\tau+18)
\end{align*}
has positive coefficients. Thus $s_1>0$ and $Q>0$, and $\mathsf S_{II}$ is invertible for any $p\ge0$. The following entry of its inverse is
\begin{align}\label{eq:checker-inv}
 (\mathsf S_{II}^{-1})_{\mathrm H_0,\mathrm V_0}
 =-\frac{s_4s_7}{D_2}
 =-\frac{9m\,s_7\,\Pi(p)}{Q(p,\tau,c)}.
\end{align}
Because $s_7>0$ for $p\ge0$, and $\Pi(p)>0$ for $p>P_\star(\rho,\gamma)$ by \eqref{eq:checker-Pi}, this entry is strictly negative. Since $\mathsf S_{II}^{-1}$ is the grid-edge principal block of the inverse of the full interior CR matrix, the latter is not inverse positive.

The degree-of-freedom minimum principle also fails for this example. Take $f=0$, impose the boundary CR degree of freedom $g_F=1$ on the right-hand vertical edge joining $(2,0)^{\top}$ and $(2,1)^{\top}$, and set all other boundary face degrees of freedom to zero. Exact elimination gives the following value on the left half of the central horizontal line:
\begin{align}\label{eq:checker-boundary}
 U_{\mathrm H_0}=-\frac{(c+12\tau)(p-6)^2\,\Pi(p)}{Q(p,\tau,c)}<0.
\end{align}
Thus, no larger uniform threshold can guarantee the face-degree-of-freedom minimum principle, even with zero forcing and non-negative boundary face values. For $c=0$ the formulas simplify through $Q(p,\tau,0)=3456\tau^2(\tau+2)(p^2+18\tau+18)$.
\end{proof}

\begin{remark}[Uniform and problem-specific thresholds]\label{rem:sharp-scope}
Theorem~\ref{thm:global-sharp} rules out a larger bound that is uniform over all allowed grids and coefficients. An individual assembled matrix may remain inverse positive at a larger P\'eclet number.
\end{remark}

\begin{remark}[Reaction lowers the global threshold]\label{rem:reaction-global}
Although reaction does not affect the local two-dimensional $Z$-matrix property (Corollary~\ref{cor:2d}), $P_\star(\rho,\gamma)$ decreases in $\gamma$ and behaves like $36/\gamma$. By \eqref{eq:dangerous-Schur}, reaction enlarges $\omega_K$ and so weakens the negative coupling created by elimination, whereas the positive right-angle coupling \eqref{eq:cell-right-angle} is unchanged; \eqref{eq:checker-inv} and \eqref{eq:checker-boundary} confirm that the reaction-free bound is not sufficient for $c>0$. For conforming $P_1$, reaction already enters the local off-diagonal entries (Remark~\ref{rem:p1}).
\end{remark}

\begin{remark}[Limits and scope]\label{rem:Pe-star-limit}
As $\rho_K\to0$, $P_\star(\rho_K,0)\to2$, the number in the classical cell-P\'eclet condition $|b|h/\nu\le2$ for central differences; $P_\star(1,0)=6(\sqrt5-2)$, and $P_\star(\rho_K,0)\sim6/\rho_K^2$ as $\rho_K\to\infty$, so weak transverse diffusion must be accounted for. Non-aligned transport and distorted pairs can be tested by \eqref{eq:paired-test}, but no sharp closed-form threshold is claimed for them.
\end{remark}

\section{Numerical illustration}\label{sec:numerics}

\subsection{Distorted paired meshes and non-aligned coefficients}\label{subsec:paired-numerics}

We check Theorem~\ref{thm:paired-inverse} on meshes obtained by mapping the vertices of an $n_x\times n_y$ grid on $[0,1]^2$ by $\Phi(s,t):=(s+t/5+st/8,\ t+s/7+st/10)^{\top}$ and joining them by straight edges; the cells are neither rectangles nor, in general, parallelograms. With cell vertices $a,b,c,d$ (bottom-left, bottom-right, top-right, top-left), cell $(i,j)$ is split into the triangles $\ell=0,1$ given by $(a,b,c),(a,c,d)$ if $i+j$ is even and by $(a,b,d),(b,c,d)$ otherwise, and these form one pair. Put $\theta_T:=1+\operatorname{mod}(i+2j+\ell,4)/10$, $\epsilon_T:=(-1)^{i+j+\ell}$, and $c_T:=c_0(1+\operatorname{mod}(2i+j+\ell,3)/5)$. The tests F0 and F12 use $(n_x,n_y)=(8,6)$, $c_0=0$ and $c_0=12$, and
\begin{align}\label{eq:warped-fixed-coeff}
 \A_T=\theta_T\begin{pmatrix}1&1/5\\1/5&4/5\end{pmatrix},
 \quad
 \bm b_T=\frac{\epsilon_T}{4}(1,1/2)^{\top},
\end{align}
so the tensor is not diagonal and the transport is not one of its eigenvectors. The tests M12 and M80 use $(n_x,n_y,c_0)=(8,6,12)$ and $(12,8,80)$ with
\begin{align}\label{eq:warped-mapped-coeff}
 \A_T=\theta_T J_T\operatorname{diag}(1,20)J_T^{\top},
 \quad
 \bm b_T=6\epsilon_T J_T(1,1/20)^{\top},
\end{align}
where $J_T$ is the Jacobian of the affine map from the unmapped to the mapped triangle; both the tensors and the transport directions vary between elements. The test Q2 concerns two pairs sharing two retained edges. With $O=(1/4,1/5)^{\top}$, $v_1=(1,0)^{\top}$, $v_2=(0,1)^{\top}$, $v_3=-v_1$, and $v_4=-v_2$, the triangles $(v_1,O,v_2)$, $(v_3,O,v_2)$, $(v_3,O,v_4)$, $(v_1,O,v_4)$ are paired as the first two and the last two; the pairs share $[O,v_1]$ and $[O,v_3]$, and the first pair is non-convex. For triangle $k$ with ordered vertices $(a_0,a_1,a_2)$ and $J_T:=[a_1-a_0,a_2-a_0]$, we set $\A_T:=J_TJ_T^{\top}$, $\bm b_T:=(-1)^kJ_T(1,0)^{\top}/4$, and $c_T:=1/10$.

All data are rational. All local tests in \eqref{eq:paired-test}, the identity between the assembled pair Schur complements, the condensation of the assembled CR matrix, and boundary reachability are verified in exact rational arithmetic. \Cref{tab:paired-check} also lists, as floating-point diagnostics, the minimal entries of $\mathsf A_{II}^{-1}$ and of the Dirichlet response matrix $H:=-\mathsf A_{II}^{-1}\mathsf A_{IB}$; for Q2 these are computed exactly, with $\mathsf A_{II}^{-1}\ge0$, $H\ge0$, and $H\bm1\le\bm1$.

\begin{table}[htbp]
\centering
\caption{Pair tests; all satisfy \eqref{eq:paired-test} exactly. $N_+$: positive original off-diagonal entries in interior rows (boundary columns included).}
\label{tab:paired-check}
\small
\setlength{\tabcolsep}{8pt}
\renewcommand{\arraystretch}{1.12}
\begin{tabular}{@{}lrrrrr@{}}
\toprule
Test & $\#I$ & $N_+$ & $\max_{K,i\ne j}(S_K)_{ij}$
 & $\min(\mathsf A_{II}^{-1})$ & $\min H$\\
\midrule
F0 & $130$ & $82$ & $-1.03\!\times\!10^{-2}$ & $3.86\!\times\!10^{-5}$ & $3.60\!\times\!10^{-5}$\\
F12 & $130$ & $82$ & $-5.81\!\times\!10^{-3}$ & $6.46\!\times\!10^{-6}$ & $5.97\!\times\!10^{-6}$\\
M12 & $130$ & $122$ & $-1.10\!\times\!10^{-1}$ & $7.40\!\times\!10^{-9}$ & $1.36\!\times\!10^{-8}$\\
M80 & $268$ & $256$ & $-1.54\!\times\!10^{-1}$ & $1.79\!\times\!10^{-10}$ & $4.34\!\times\!10^{-10}$\\
Q2 & $4$ & $2$ & $-1.82\!\times\!10^{-1}$ & $6.01\!\times\!10^{-2}$ & $7.62\!\times\!10^{-2}$\\
\bottomrule
\end{tabular}
\end{table}

The criterion is sufficient but not necessary. Retaining \eqref{eq:warped-fixed-coeff} with $(n_x,n_y,c_0)=(12,8,12)$ gives a positive pair Schur off-diagonal entry, while the computed inverse and boundary response remain non-negative. On the $8\times6$ mesh with $c_0=12$ and transport magnitude $6$ instead of $1/4$, the criterion fails and $\min H\approx-0.0170$, although $\mathsf A_{II}^{-1}\ge0$ numerically; thus neither the pairing nor inverse positivity of $\mathsf A_{II}$ alone supplies the boundary maximum principle.

\subsection{Exact four-cell threshold test}

\Cref{tab:sharp-check} lists the exact values \eqref{eq:checker-boundary}; the rows with $\gamma>0$ show that the reaction-free threshold $P_\star(\rho,0)$ is not sufficient when reaction is present.
\begin{table}[htbp]
\centering
\caption{Internal face value $U_{\mathrm H_0}$ on the four-cell checkerboard with $\tau=\rho^{-2}$ and $c=\gamma\tau$. The sign changes at the predicted uniform threshold $P_\star=P_\star(\rho,\gamma)$.}
\label{tab:sharp-check}
\small
\setlength{\tabcolsep}{8pt}
\renewcommand{\arraystretch}{1.12}
\begin{tabular}{@{}rrrrrr@{}}
\toprule
$\rho$ & $\gamma$ & $P_\star(\rho,0)$ & $P_\star(\rho,\gamma)$
 & $U_{\mathrm H_0}(0.99P_\star)$ & $U_{\mathrm H_0}(1.01P_\star)$\\
\midrule
$1$ & $0$ & $1.416408$ & $1.416408$ & $+2.45\times10^{-4}$ & $-2.42\times10^{-4}$\\
$1/8$ & $0$ & $1.986230$ & $1.986230$ & $+2.63\times10^{-7}$ & $-2.58\times10^{-7}$\\
\midrule
$2$ & $10$ & $0.796693$ & $0.658911$ & $+1.72\times10^{-4}$ & $-1.71\times10^{-4}$\\
$1$ & $10$ & $1.416408$ & $1.027756$ & $+2.24\times10^{-5}$ & $-2.22\times10^{-5}$\\
$1$ & $100$ & $1.416408$ & $0.289646$ & $+6.20\times10^{-8}$ & $-6.19\times10^{-8}$\\
\bottomrule
\end{tabular}
\end{table}

\FloatBarrier
\subsection{A global anisotropic-mesh experiment}

Let $\Omega=(0,1)^2$ and consider
\begin{align}\label{eq:global-test-pde}
 -\nu\Delta u+(\bm b\cdot\grad)u=0,
 \quad
 u=1-x\quad\text{on }\partial\Omega,
\end{align}
with $\nu=5\times10^{-3}$ and $c=0$. The boundary values lie in $[0,1]$, so the continuous maximum principle gives $0\le u\le1$. The mesh is obtained from a $16\times128$ rectangular partition with cells $K_{ij}$, $0\le i\le15$, $0\le j\le127$, counted from the bottom-left corner. The cell $K_{ij}$ is divided by the diagonal joining its bottom-left and top-right corners if $i+j$ is even, and by the other diagonal otherwise. Thus, $h_x/h_y=8$. Every triangle is right-angled with $H_T/h_T=2\sqrt{1+(h_y/h_x)^2}\simeq2.016$, so the family is anisotropic but uniformly semi-regular.

We take the horizontal transport field $\bm b(x,y)=(B(y),0)^{\top}$, where
\begin{align}\label{eq:transport-band}
 B(y)=
 \begin{cases}
 \displaystyle
 \sin^2\!\left(\pi\frac{y-0.30}{0.40}\right),&0.30<y<0.70,\\[2mm]
 0,&\text{otherwise}.
 \end{cases}
\end{align}
For assembly, the transport is replaced on each element by the barycentric sample $\bm b_T=(B(y_T),0)^{\top}$. The prescribed CR boundary degrees of freedom are the exact face averages of $u=1-x$, which equal the midpoint values. The mesh contains $4096$ triangles and $6288$ face unknowns. The standard unstabilised CR matrix is assembled from these element data.

The unstabilised method gives $\min_FU_F=0$ and $\max_FU_F=1.9328$, with $131$ face values outside $[0,1]$. On any triangle adjoining the right side of its cell, the right-angle coupling of Remark~\ref{rem:right-angle} gives $\eta_T^{\mathrm{mon}}=2B(y_T)/(3h_x)$; the local defect is positive throughout the transport band for any $\nu$ and cannot indicate when the assembled problem satisfies the maximum principle.

We vary the diffusion coefficient. Here, $\rho=r=h_y/h_x=1/8$, $\gamma=0$, and $P_\star(1/8,0)=1.98623\ldots$, so Theorem~\ref{thm:inverse-monotonicity} guarantees both inequalities in \eqref{eq:inverse-positive-rect} and the maximum principle of Theorem~\ref{thm:DMP} for $\nu\ge h_x/P_\star(1/8,0)=0.031467$ when $\overline B=1$. Numerically, both properties already hold at $\nu=3\times10^{-2}$, although the assembled matrix has $816$ positive right-angle off-diagonal entries ($764$ in $\mathsf A_{II}$ and $52$ in $\mathsf A_{IB}$). A bisection places the loss of $\mathsf A_{II}^{-1}\ge0$ between $\nu=0.02187$ and $\nu=0.02191$, and the loss of the face-degree-of-freedom maximum principle for boundary data in $\{0,1\}$ between $\nu=0.02202$ and $\nu=0.02204$. In the window between these two values, $\mathsf A_{II}^{-1}\ge0$ holds, while $-\mathsf A_{II}^{-1}\mathsf A_{IB}$ has negative entries; for example, at $\nu=0.02191$ boundary data in $\{0,1\}$ produce the interior value $1.0003$ (Remark~\ref{rem:AII-alone}). The observed transition, at a mesh-P\'eclet number of about $2.84$, shows that \eqref{eq:Pe-condition} is conservative by a factor of about $1.43$ in $\nu$ for this transport field (Remark~\ref{rem:sharp-scope}).

When the sampled transport vectors are rotated by $45^\circ$ or $90^\circ$, the maximum principle is lost at $\nu\approx0.0188$ and $\nu\approx0.0194$, respectively; no sharp threshold is claimed for such non-aligned transport, to which Theorem~\ref{thm:paired-inverse} applies whenever its local tests hold.

\section{Concluding remarks}

The local $Z$-matrix conditions of the consistent CR discretisation admit an exact geometric characterisation, which in two dimensions is a balance condition on the two largest angles in the diffusion metric. On meshes with an element pairing, a finite local condensation test gives inverse positivity and a face-degree-of-freedom maximum principle without coefficient alignment or convex pairs; on rectangular triangulations it yields a sharp uniform P\'eclet threshold, which reaction lowers although it is neutral for the local two-dimensional sign conditions. Sharp thresholds for non-aligned coefficients and criteria without a pairing remain open.

\section*{Statements and Declarations}
\noindent\textbf{Funding.} The author received no external funding for this research.

\noindent\textbf{Competing interests.} The author declares no relevant financial or non-financial competing interests.

\noindent\textbf{Data and code availability.} All parameters for the numerical experiments are specified in the manuscript; no external datasets were used. The author's custom numerical and symbolic verification scripts are not publicly available.

\noindent\textbf{Use of AI tools.} The research questions and main ideas were formulated by the author. ChatGPT (OpenAI) was used to assist with manuscript preparation, mathematical and reference checks, and the development of code for symbolic and numerical verification. The author checked the resulting material and takes full responsibility for the manuscript.


\begin{thebibliography}{99}

\bibitem[Azimzadeh and Forsyth(2016)]{AzimzadehForsyth2016}
Azimzadeh, P., Forsyth, P. A.: \emph{Weakly chained matrices, policy iteration, and impulse control}, SIAM J. Numer. Anal., 54 (2016), pp.~1341--1364. \url{https://doi.org/10.1137/15M1043431}

\bibitem[Barrenechea et~al.(2016)]{BarrenecheaJohnKnobloch2016}
Barrenechea, G. R., John, V., Knobloch, P.: \emph{Analysis of algebraic flux correction schemes}, SIAM J. Numer. Anal., 54 (2016), pp.~2427--2451. \url{https://doi.org/10.1137/15M1018216}

\bibitem[Barrenechea et~al.(2024)]{BarrenecheaJohnKnobloch2024}
Barrenechea, G. R., John, V., Knobloch, P.: \emph{Finite element methods respecting the discrete maximum principle for convection--diffusion equations}, SIAM Rev., 66 (2024), pp.~3--88. \url{https://doi.org/10.1137/22M1488934}

\bibitem[Berman and Plemmons(1994)]{BermanPlemmons1994}
Berman, A., Plemmons, R. J.: \emph{Nonnegative Matrices in the Mathematical Sciences}, Classics in Applied Mathematics 9, SIAM, Philadelphia, 1994. \url{https://doi.org/10.1137/1.9781611971262}

\bibitem[Brandts et~al.(2008)]{BrandtsKorotovKrizek2008}
Brandts, J. H., Korotov, S., K\v{r}\'i\v{z}ek, M.: \emph{The discrete maximum principle for linear simplicial finite element approximations of a reaction--diffusion problem}, Linear Algebra Appl., 429 (2008), pp.~2344--2357. \url{https://doi.org/10.1016/j.laa.2008.06.011}

\bibitem[Ciarlet and Raviart(1973)]{CiarletRaviart1973}
Ciarlet, P. G., Raviart, P.-A.: \emph{Maximum principle and uniform convergence for the finite element method}, Comput. Methods Appl. Mech. Engrg., 2 (1973), pp.~17--31. \url{https://doi.org/10.1016/0045-7825(73)90019-4}

\bibitem[Crouzeix and Raviart(1973)]{CrouzeixRaviart1973}
Crouzeix, M., Raviart, P.-A.: \emph{Conforming and nonconforming finite element methods for solving the stationary Stokes equations I}, RAIRO Anal. Num\'er., 7 (1973), no.~R3, pp.~33--75. \url{https://doi.org/10.1051/m2an/197307R300331}

\bibitem[Draganescu et~al.(2005)]{DraganescuDupontScott2005}
Dr\u{a}g\u{a}nescu, A., Dupont, T. F., Scott, L. R.: \emph{Failure of the discrete maximum principle for an elliptic finite element problem}, Math. Comp., 74 (2005), pp.~1--23. \url{https://doi.org/10.1090/S0025-5718-04-01651-5}

\bibitem[Eymard et~al.(2006)]{EymardHilhorstVohralik2006}
Eymard, R., Hilhorst, D., Vohral\'ik, M.: \emph{A combined finite volume--nonconforming/mixed-hybrid finite element scheme for degenerate parabolic problems}, Numer. Math., 105 (2006), pp.~73--131. \url{https://doi.org/10.1007/s00211-006-0036-z}

\bibitem[Huang(2011)]{Huang2011}
Huang, W.: \emph{Discrete maximum principle and a Delaunay-type mesh condition for linear finite element approximations of two-dimensional anisotropic diffusion problems}, Numer. Math. Theory Methods Appl., 4 (2011), pp.~319--334. \url{https://doi.org/10.4208/nmtma.2011.m1024}

\bibitem[Huang and Wang(2015)]{HuangWang2015}
Huang, W., Wang, Y.: \emph{Discrete maximum principle for the weak Galerkin method for anisotropic diffusion problems}, Commun. Comput. Phys., 18 (2015), pp.~65--90. \url{https://doi.org/10.4208/cicp.180914.121214a}

\bibitem[Ishizaka et~al.(2021)]{IshizakaKobayashiSuzukiTsuchiya2021}
Ishizaka, H., Kobayashi, K., Suzuki, R., Tsuchiya, T.: \emph{A new geometric condition equivalent to the maximum angle condition for tetrahedrons}, Comput. Math. Appl., 99 (2021), pp.~323--328. \url{https://doi.org/10.1016/j.camwa.2021.08.017}

\bibitem[Ishizaka et~al.(2021a)]{IshizakaKobayashiTsuchiya2021CRRT}
Ishizaka, H., Kobayashi, K., Tsuchiya, T.: \emph{Crouzeix--Raviart and Raviart--Thomas finite-element error analysis on anisotropic meshes violating the maximum-angle condition}, Jpn. J. Ind. Appl. Math., 38 (2021), pp.~645--675. \url{https://doi.org/10.1007/s13160-020-00455-7}

\bibitem[Ishizaka et~al.(2021b)]{IshizakaKobayashiTsuchiya2021General}
Ishizaka, H., Kobayashi, K., Tsuchiya, T.: \emph{General theory of interpolation error estimates on anisotropic meshes}, Jpn. J. Ind. Appl. Math., 38 (2021), pp.~163--191. \url{https://doi.org/10.1007/s13160-020-00433-z}

\bibitem[Ishizaka et~al.(2023)]{IshizakaKobayashiTsuchiya2023}
Ishizaka, H., Kobayashi, K., Tsuchiya, T.: \emph{Anisotropic interpolation error estimates using a new geometric parameter}, Jpn. J. Ind. Appl. Math., 40 (2023), pp.~475--512. \url{https://doi.org/10.1007/s13160-022-00535-w}

\bibitem[Knobloch(2023)]{Knobloch2023}
Knobloch, P.: \emph{An algebraically stabilized method for convection--diffusion--reaction problems with optimal experimental convergence rates on general meshes}, Numer. Algorithms, 94 (2023), pp.~547--580. \url{https://doi.org/10.1007/s11075-023-01511-2}

\bibitem[Li and Zhang(2020)]{LiZhang2020}
Li, H., Zhang, X.: \emph{On the monotonicity and discrete maximum principle of the finite difference implementation of $C^0$--$Q^2$ finite element method}, Numer. Math., 145 (2020), pp.~437--472. \url{https://doi.org/10.1007/s00211-020-01110-6}

\bibitem[Lorenz(1977)]{Lorenz1977}
Lorenz, J.: \emph{Zur Inversmonotonie diskreter Probleme}, Numer. Math., 27 (1977), pp.~227--238. \url{https://doi.org/10.1007/BF01396643}

\bibitem[Lu et~al.(2014)]{LuHuangQiu2014}
Lu, C., Huang, W., Qiu, J.: \emph{Maximum principle in linear finite element approximations of anisotropic diffusion--convection--reaction problems}, Numer. Math., 127 (2014), pp.~515--537. \url{https://doi.org/10.1007/s00211-013-0595-8}

\bibitem[Mao and Zhang(2026)]{MaoZhang2026}
Mao, S., Zhang, M.: \emph{A second-order maximum-principle-preserving Crouzeix--Raviart finite element method for time-dependent transport equation}, arXiv:2604.26336 (2026). \url{https://arxiv.org/abs/2604.26336}

\bibitem[Moller(2013)]{Moller2013}
M\"oller, M.: \emph{Algebraic flux correction for nonconforming finite element discretizations of scalar transport problems}, Computing, 95 (2013), pp.~425--448. \url{https://doi.org/10.1007/s00607-012-0276-y}

\bibitem[Ohmori(1981)]{Ohmori1981}
Ohmori, K.: \emph{Correction to ``The discrete maximum principle for nonconforming finite element approximations to stationary convective diffusion equations''}, Math. Rep. Toyama Univ., 4 (1981), pp.~179--182.

\bibitem[Xu and Zikatanov(1999)]{XuZikatanov1999}
Xu, J., Zikatanov, L.: \emph{A monotone finite element scheme for convection--diffusion equations}, Math. Comp., 68 (1999), pp.~1429--1446. \url{https://doi.org/10.1090/S0025-5718-99-01148-5}

\end{thebibliography}
\end{document}